\documentclass[11pt, reqno]{amsart}

\usepackage[margin=2cm]{geometry}
\usepackage{amssymb}
\usepackage[OT2, T1]{fontenc}
\usepackage[usenames,dvipsnames]{color}
\usepackage{amsmath}
\usepackage{amsthm}
\usepackage{amsfonts}
\usepackage{mathabx}
\usepackage[mathscr]{eucal}
\usepackage[absolute]{textpos} 
\usepackage{colortbl}
\usepackage{array}
\usepackage{geometry}
\usepackage{hyperref}
\usepackage{epigraph}
\usepackage{amscd}
\usepackage[all,cmtip]{xy}
\usepackage{tikz-cd}
\usepackage{enumitem}
\usepackage{dynkin-diagrams}
\usepackage{cleveref}
\usepackage{mathrsfs}
\usepackage[new]{old-arrows}

\newtheoremstyle{thms}{0.2em}{0.2em}{\itshape}{}{\bfseries}{.}{ }{}
\theoremstyle{thms}

\usepackage[american]{babel}

\usepackage[citestyle=alphabetic,bibstyle=alphabetic]{biblatex}

\newtheoremstyle{thms}{0.2em}{0.2em}{\itshape}{}{\bfseries}{.}{ }{}

\theoremstyle{plain}

\theoremstyle{definition}

\newtheorem{theorem}{Theorem}[section]
\newtheorem{lemma}[theorem]{Lemma}
\newtheorem{corollary}[theorem]{Corollary}

\newtheorem{proposition}[theorem]{Proposition}
\newtheorem{remark}[theorem]{Remark}
\newtheorem{conjecture}[theorem]{Conjecture}

\newtheorem{definition-proposition}[theorem]{Definition-Proposition}

\newtheorem{question}[theorem]{Question}

\makeatletter
\newcommand*{\relrelbarsep}{.386ex}
\newcommand*{\relrelbar}{%
  \mathrel{%
    \mathpalette\@relrelbar\relrelbarsep
  }%
}
\newcommand*{\@relrelbar}[2]{%
  \raise#2\hbox to 0pt{$\m@th#1\relbar$\hss}%
  \lower#2\hbox{$\m@th#1\relbar$}%
}
\providecommand*{\rightrightarrowsfill@}{%
  \arrowfill@\relrelbar\relrelbar\rightrightarrows
}
\providecommand*{\leftleftarrowsfill@}{%
  \arrowfill@\leftleftarrows\relrelbar\relrelbar
}
\providecommand*{\xrightrightarrows}[2][]{%
  \ext@arrow 0359\rightrightarrowsfill@{#1}{#2}%
}
\providecommand*{\xleftleftarrows}[2][]{%
  \ext@arrow 3095\leftleftarrowsfill@{#1}{#2}%
}
\makeatother

\makeatletter
\newcommand*{\da@rightarrow}{\mathchar"0\hexnumber@\symAMSa 4B }
\newcommand*{\da@leftarrow}{\mathchar"0\hexnumber@\symAMSa 4C }
\newcommand*{\xdashrightarrow}[2][]{%
  \mathrel{%
    \mathpalette{\da@xarrow{#1}{#2}{}\da@rightarrow{\,}{}}{}%
  }%
}
\newcommand{\xdashleftarrow}[2][]{%
  \mathrel{%
    \mathpalette{\da@xarrow{#1}{#2}\da@leftarrow{}{}{\,}}{}%
  }%
}
\newcommand*{\da@xarrow}[7]{%
  \sbox0{$\ifx#7\scriptstyle\scriptscriptstyle\else\scriptstyle\fi#5#1#6\m@th$}%
  \sbox2{$\ifx#7\scriptstyle\scriptscriptstyle\else\scriptstyle\fi#5#2#6\m@th$}%
  \sbox4{$#7\dabar@\m@th$}%
  \dimen@=\wd0 %
  \ifdim\wd2 >\dimen@
    \dimen@=\wd2 %
  \fi
  \count@=2 %
  \def\da@bars{\dabar@\dabar@}%
  \@whiledim\count@\wd4<\dimen@\do{%
    \advance\count@\@ne
    \expandafter\def\expandafter\da@bars\expandafter{%
      \da@bars
      \dabar@ 
    }%
  }%
  \mathrel{#3}%
  \mathrel{%
    \mathop{\da@bars}\limits
    \ifx\\#1\\%
    \else
      _{\copy0}%
    \fi
    \ifx\\#2\\%
    \else
      ^{\copy2}%
    \fi
  }%
  \mathrel{#4}%
}
\makeatother

\DeclareMathOperator{\Alb}{\mathrm{Alb}}	
\DeclareMathOperator{\Aut}{\mathrm{Aut}}		

\DeclareMathOperator{\End}{End} 
\DeclareMathOperator{\Frac}{Frac} 

\DeclareMathOperator{\GL}{GL}	
	
\DeclareMathOperator{\Id}{Id} 

\DeclareMathOperator{\lcm}{lcm}

\DeclareMathOperator{\Proj}{Proj}	
	
\DeclareMathOperator{\pr}{pr}	

\DeclareMathOperator{\Sym}{Sym}
\DeclareMathOperator{\Span}{Span}
 
\DeclareMathOperator{\Spec}{Spec}		

\DeclareMathOperator{\Tr}{Tr}	       

\title{Smooth projective D-affine varieties are Fano}
\author{Shang Li}
\address{Tsinghua University, Yau Mathematical Sciences Center, Beijing, China}
\email{shangli@tsinghua.edu.cn}
\date{\today}

\begin{document}

\setcounter{tocdepth}{1}

\maketitle

\begin{abstract}
   The celebrated Beilinson--Bernstein localization theorem implies that every flag variety in characteristic zero is D-affine. In this paper, we focus on the inverse: how far a smooth projective D-affine variety over $\mathbb{C}$ is from being a flag variety. We show that a smooth projective D-affine variety over $\mathbb{C}$ is Fano, and has a nef and big tangent bundle. The main techniques of our proof consist of reduction to positive characteristic and an analysis of Azumaya structure of crystalline differential operators in positive characteristic.
\end{abstract}

\tableofcontents

\pagestyle{plain}

\section{Introduction}

Let $X$ be a smooth projective variety over an algebraically closed field $k$, and let $\mathscr{D}_X$ be the sheaf of differential operators on $X$. Recall that $X$ is called D-affine if, for any quasi-coherent $\mathscr{D}_X$-module $\mathscr{F}$, we have 
\begin{itemize}
    \item $H^i(X,\mathscr{F})=0, \text{for any } i\geq 1;$
    \item if $\Gamma(X, \mathscr{F})=0$, then $\mathscr{F}=0$.
\end{itemize}
Equivalently, 
the global section functor induces an equivalence of categories
$$
\Gamma(X,-)\colon
\mathrm{Mod}_{\mathrm{qc}}(\mathscr{D}_X)
\xrightarrow{\sim}
\mathrm{Mod}\bigl(\Gamma(X,\mathscr{D}_X)\bigr),
$$
where $\mathrm{Mod}_{\mathrm{qc}}(\mathscr{D}_X)$ indicates the category of left quasi-coherent $\mathscr{D}_X$-modules (see \cite[Definition~1.4.2, Proposition~1.4.4 and Corollary~1.4.15]{Dmodulesperversesheavesandrep}).

One of the original motivations for studying D-affinity comes from geometric representation theory. In their celebrated proof of the Kazhdan–Lusztig multiplicity conjecture (\cite{localisationdegmodules}), Beilinson and Bernstein establish the D-affinity of flag varieties in characteristic zero, which enables them to relate the composition multiplicities of Verma modules to the (local) intersection cohomology of Schubert varieties (see also \cite{LocalizationofrepresentationsofreductiveLiealgebras}).

D-affinity breaks down for some flag varieties in positive characteristic (\cite{Daffinitypositivecahracteristic}), while flag varieties are the only known examples of smooth projective D-affine varieties over $\mathbb{C}$. Thus, a natural question arises:
\begin{question}\label{questionflag}
    Is every smooth projective D-affine variety over $\mathbb{C}$ isomorphic to a flag variety? 
\end{question}
Thomsen proves that every smooth projective D-affine toric variety is a product of projective spaces (\cite[Theorem~1]{Daffinityandtoricvarieties}). Langer proves, among other things, that (apart from some small characteristics) every smooth projective D-affine surface is isomorphic to either $\mathbb{P}^2_{k}$ or $\mathbb{P}^1_{k}\times_{k}\mathbb{P}^1_{k}$ in \cite[Theorem~0.3]{OnsmoothprojectiveD-affinevarieties}. 

The main result of this paper is the following:
\begin{theorem}\label{introductionmaintheorem}
    (\Cref{propositionbigness}, \Cref{propositionnefness}, \Cref{theoremfano}) Let $X$ be a smooth projective D-affine variety (of positive dimension) over $\mathbb{C}$. Then,
    the tangent bundle $T_X$ is big and nef, and $X$ is Fano, in particular is rationally connected.
\end{theorem}

Langer proves that a smooth projective D-affine variety over an algebraically closed field of charateristic $0$ is uniruled (\cite[Theorem~0.1.4]{OnsmoothprojectiveD-affinevarieties}), and, among other things, that a smooth projective D-affine threefold is rationally
connected in characteristic zero (\cite[Proposition~6.3]{OnsmoothprojectiveD-affinevarieties}). He also points out that his results strongly suggest that a smooth projective D-affine varieties in characteristic zero is rationally connected (\cite[Remark~3.8]{OnsmoothprojectiveD-affinevarieties}). One of the motivations of \Cref{introductionmaintheorem} is to strengthen his results.

Another motivation of \Cref{introductionmaintheorem} is the following well-known conjecture (\cite{CampanaPeternell}): 
\begin{conjecture}
    (Campana--Peternell) Every complex Fano manifold with nef tangent bundle is a rational homogeneous variety, i.e., isomorphic to $G/P$ for some connected semisimple algebraic group $G$ and some parabolic subgroup $P\subseteq G$.
\end{conjecture}
\noindent
\Cref{introductionmaintheorem} reduces Question~\ref{questionflag} to the Campana--Peternell conjecture. Recently, Jiang and Li propose a proof of the Campana–Peternell conjecture (\cite{classificationfanomanifoldsnef}). Together with our \Cref{introductionmaintheorem}, their proposed result would yield a complete affirmative answer to Question~\ref{questionflag}.

\subsection{Outline of the proof of \Cref{introductionmaintheorem}}
For the convenience of the reader, we briefly discuss the main ideas of the proof of \Cref{introductionmaintheorem}. Notations are explained in \Cref{Notations}.

\subsubsection{Bigness}

The bigness of $T_X$ follows essentially from Langer’s argument in the proof of \cite[Proposition~3.1]{OnsmoothprojectiveD-affinevarieties}. For any ample line bundle $\mathscr{L}$ on $X$, the D-affinity of $X$ ensures that $\mathscr{D}_X\otimes_{\mathscr{O}_X}\mathscr{L}^{-1}$ admits a nonzero global section. Then, the PBW theorem yields a nonzero global section of $\Sym^m \mathscr{T}_X\otimes_{\mathscr{O}_X} \mathscr{L}^{-1}$ for some $m>0$,
which gives an effective Cartier divisor on $\mathbb{P}_X(T_X)$.
We eventually conclude that $\mathscr{O}_{\mathbb{P}_X(T_X)}(1)$ is big by Kodaira’s lemma (see \Cref{propositionbigness}).

\subsubsection{Nefness}
We first use the D-affinity of $X$ to show that the natural map given by the right $\mathscr{O}_X$-module structure of $\mathscr{D}_X$
$$\Gamma(X,\mathscr{D}_X)\otimes_{\mathbb{C}}\mathscr{O}_X
\longrightarrow\mathscr{D}_X,\qquad
P\otimes f\longmapsto Pf,$$
is surjective (\Cref{propofsurjectivity}). In other words, every local differential operator can be expressed locally as a finite sum of global differential operators with regular functions as coefficients on the right. By spreading out $X$ to a smooth projective family over a finitely generated $\mathbb{Z}$-algebra, we then show that this property is preserved for crystalline differential operators on a fiber $Y$ in positive characteristic (\Cref{globalcorollary}). 

By a theorem of Bezrukavnikov, Mirković and Rumynin (\Cref{azumayatheorem}), the sheaf of crystalline differential operators on $Y$ can be viewed as an Azumaya algebra over the Frobenius-twisted cotangent bundle $T^*_{Y^{(1)}}$. Our key observation is that the global generation property established above, together with the Azumaya structure, implies that, for every nonzero cotangent vector in $T^*_{Y^{(1)}}$, there exists a homogeneous global function of positive degree on $T^*_{Y^{(1)}}$ that does not vanish at that vector (\Cref{corollarydetect}). Geometrically, this means that a positive tensor power of the tautological line bundle on $\mathbb{P}_Y(T_Y)$ is globally generated (\Cref{propnefness}). Consequently, $T_Y$ is nef.

Finally, since the degree of a line bundle on a curve is preserved under specialization, we show that the nefness of $T_Y$ implies that of $T_X$ (\Cref{propositionnefness}).

\subsubsection{Fano conclusion}

We apply a theorem of Demailly, Peternell and Schneider (\cite[Main Theorem~3.5(ii),(iii)]{Demailly}), which asserts that every compact K\"{a}hler manifold with nef tangent bundle admits a connected finite étale cover whose Albanese morphism is a smooth fibration with Fano fibers. We show that the D-affinity of $X$ implies that the Albanese variety $\Alb(X)$ is trivial. Combining with the fact that $\pi_1^{\mathrm{\acute et}}(X)=1$ proved by Langer, we conclude that $X$ is Fano by realizing $X$ as a fiber in the aforementioned theorem (see \Cref{theoremfano}).

\subsection{Conventions and notations}\label{Notations}
Throughout this paper, we use $\delta_{ij}$ to denote the Kronecker delta, i.e., $\delta_{ij}=1$ if $i=j$ and $\delta_{ij}=0$ otherwise.

For a morphism of schemes $f\colon X\longrightarrow Y$, let $\mathscr{D}_{X/Y}$ be the sheaf of relative differential operators, c.f., \cite[\S~16.8]{EGAIV4}.
When $Y$ is the spectrum of a field, we often omit $Y$ from the notation. In this case, the $\mathscr{D}_X$ is naturally an $(\mathscr{O}_X,\mathscr{O}_X)$-bimodule. We adopt the following notational conventions to distinguish the right $\mathscr{O}_X$-module structure of $\mathscr{D}_X$ from the natural action of $\mathscr{D}_X$ on $\mathscr{O}_X$.
For local sections $d\in\mathscr{D}_X$ and $f\in\mathscr{O}_X$ (wherever they are both defined), we write
\begin{itemize}
    \item $df\in\mathscr{D}_X$ for the product of $d$ and $f$ in $\mathscr{D}_X$. In other words, $(df)(g)=d(fg)$ for any local section $g\in \mathscr{O}_X$.
  This defines the right $\mathscr{O}_X$-module structure on $\mathscr{D}_X$.
  \item $d(f)\in\mathscr{O}_X$ for the resulting function obtained by applying the differential operator $d$ to $f$.
\end{itemize}

For a morphism of schemes $f\colon X\longrightarrow Y$, let $\mathscr{O}_{X/Y}\coloneq f_{\ast}(\mathscr{O}_X)$.

Let $Y$ be a scheme over an algebraically closed field $k$ of characteristic $p\textgreater 0$. Let $F_k: k\rightarrow k, a\mapsto a^p$. We denote the Frobenius twist $Y\times_{k, F_k}k$ of $Y$ by $Y^{(1)}$, and denote the relative Frobenius morphism by $F_{Y/k}: Y\rightarrow Y^{(1)}$. The $F_{Y/k}$ is a universal homeomorphism (\cite[0CCB]{stacks-project}), and $\mathscr{O}_{Y^{(1)}}=\mathscr{O}_{Y}$ holds as sheaves of rings. The $k$-structure of $\mathscr{O}_{Y^{(1)}}$ is given by $a\cdot f=a^{1/p}f$ for $a\in k$ and $f\in \mathscr{O}_{Y^{(1)}}$. Denote by
$$
F_{Y/k}^{\#}:
\mathcal O_{Y^{(1)}}
\longrightarrow
F_{Y/k*}\mathcal O_Y.
$$
the homomorphism of structure sheaves induced by the relative Frobenius $F_{Y/k}$.

For a smooth scheme $X$ over a scheme $S$, we will denote by $T_{X/S}$ and $T_{X/S}^{\ast}$ the (co)tangent bundles, and denote by $\mathscr{T}_{X/S}$ and $\mathscr{T}_{X/S}^{\ast}$ the sheaves of sections of $T_{X/S}$ and $T_{X/S}^{\ast}$. For a vector field $v\in \Gamma(U, T_{X/S})$ over an open subscheme $U\subset X$ and an $S$-point $y\in U(S)$, we denote by $v_y$ the pullback of $v$ along $y$.
Denote by $\mathbb{P}_X(T_X)\coloneq \Proj_X(\Sym_{\mathscr{O}_X}\mathscr{T}_X)$ the projectivization of $T_X$ (parametrizing \emph{hyperplanes} in the fibres of $T_X$). Let $U_{\mathscr{O}_X}(\mathscr{T}_{X/S})$ denote the enveloping algebra of $\mathscr{T}_{X/S}$; the sheaf $U_{\mathscr{O}_X}(\mathscr{T}_{X/S})$ is usually called the sheaf of crystalline differential operators.
When the base $S$ is the spectrum of a field, we often omit $S$ from the notations. 

Let $X$ be a smooth projective variety over a field. A line bundle $\mathscr{L}$ over $X$ is \emph{nef} (numericallly effective) if, for any closed integral curve $C\subset X$, we have $\deg(\mathscr{L}\vert_C) \geq 0$. A vector bundle $E$ over $X$ is called nef (resp., big) if $\mathscr{O}_{\mathbb{P}_X(E)}(1)$ is a nef (resp., big) line bundle over $\mathbb{P}_X(E)$.

For a field $K$ and an integer $d\in \mathbb{Z}_{\geq 0}$, we denote by $M_d(K)$ the $K$-algebra of $d\times d$ matrices with entries in $K$. Denote by $I_d\in M_d(K)$ the identity matrix.

For a projective scheme $X$ over a field $k$ and a coherent sheaf $\mathscr{F}$ on $X$, denote the \emph{Euler characteristic} of $\mathscr{F}$ by 
$$\chi(\mathscr{F})\coloneq \sum_{i\geq 0} (-1)^i\dim_k H^i(X, \mathscr{F}).$$

Let $G$ be a commutative group scheme over a field $k$, let $l\neq \mathrm{char}(k)$ be a prime number. Denote the $l$-adic Tate module of $G$ by 
$$\mathrm{T}_{l}(G)\coloneq \varprojlim_{n\geq 1}G[l^n](\overline{k}),$$
where $G[l^n]$ is the kernel of the multiplication-by-$l^n$ morphism on $G$.

Let $k$ be a field, and let $B$ be a $k$-algebra (not necessarily commutative) generated by $x_1,\ldots,x_r\in B$. By a monomial in the generators, we mean an \emph{expression} of the form
$$w=x_{i_1}\cdots x_{i_l},
\qquad i_1,\ldots,i_l\in\{1,\ldots,r\}.$$
We call $l$ the \emph{length} of $w$, under the convention that the empty monomial has zero length and equals to the identity of $B$. Since the generators $x_1,\ldots,x_r$ may satisfy nonhomogeneous relations, distinct monomials of different lengths may represent the same element of $B$. We emphasize that the length here refers to the chosen monomial expression, rather than to the element of $B$ it represents.

\subsection{Acknowledgments}
The author heartfully thanks Fei Chen for suggesting this problem to me and helpful conversations.

\subsection{Al Disclosure Statements}
AI (Chat-GPT) was used as a research assistant to explore the literature and related topics, and for spell-checking and help with grammar.

\section{Bigness}
Since the proof of the bigness of $T_X$ is relatively straightforward and independent of the rest of this paper, we address it first in this section. 
Our proof is inspired by Langer’s argument in the proof of \cite[Proposition~3.1]{OnsmoothprojectiveD-affinevarieties}. Let $X$ be a smooth projective D-affine variety (of positive dimension) over $\mathbb{C}$.

\begin{proposition}\label{propositionbigness}
    The tangent bundle $T_X$ is big.
\end{proposition}

\begin{proof}
    Let $\pi\colon \mathbb{P}_X(T_X)\to X$ be the natural projection. Since $\mathscr{O}_{\mathbb{P}_X(T_X)}(1)$ is relatively ample over $X$, we can choose an ample line bundle $\mathscr{L}$ on $X$ such that $\mathscr{O}_{\mathbb{P}_X(T_X)}(1)\otimes_{\mathscr{O}_{\mathbb{P}_X(T_X)}}\pi^*\mathscr{L}$
    is ample on $\mathbb{P}_X(T_X)$ (\cite[\nopp 0892]{stacks-project}).

    Consider the left $\mathscr{D}_X$-module $\mathscr{D}_X\otimes_{\mathscr{O}_X}\mathscr{L}^{-1}$, where the tensor product is taken with respect to the right $\mathscr{O}_X$-module structure of $\mathscr{D}_X$.
    Since $\mathscr{L}^{-1}$ is locally trivial, $\mathscr{D}_X\otimes_{\mathscr{O}_X}\mathscr{L}^{-1}$ is locally isomorphic to $\mathscr{D}_X$, hence is nonzero.
    By the D-affinity of $X$, there is a nonzero global section $s\in \Gamma(X, \mathscr{D}_X\otimes_{\mathscr{O}_X}\mathscr{L}^{-1})$.

    Recall that there is an order filtration on $\mathscr{D}_X$: $\mathscr{O}_X=F_0\mathscr{D}_X\subset F_1\mathscr{D}_X \subset\cdots\subset\mathscr{D}_X$. Since $X$ is quasi-compact, there exists a smallest integer $m\geq 0$ such that 
    $$s\in \Gamma(X,(F_m\mathscr{D}_X)\otimes_{\mathscr{O}_X}\mathscr{L}^{-1}).$$ 
    Since $\mathscr{L}$ is ample and $\dim X\textgreater 0$, we have $\Gamma(X,\mathscr{L}^{-1})=0$ (see, for instance, \cite[Chapter~III, Remark~7.15]{HartshorneGTM52}). Hence $m\textgreater0$.

    By the PBW theorem, we have $\mathrm{gr}_m\mathscr{D}_X\simeq \Sym^m\mathscr{T}_X$. Let 
    $$\sigma_m\colon F_m\mathscr{D}_X \longrightarrow \mathrm{gr}_m\mathscr{D}_X\simeq \Sym^m\mathscr{T}_X,$$
    where the first arrow is the natural quotient morphism.
    Tensoring the corresponding short exact sequence with $\mathscr{L}^{-1}$, by the flatness of $\mathscr{L}^{-1}$, we obtain a short exact sequence
    $$0\longrightarrow
F_{m-1}\mathscr{D}_X\otimes_{\mathscr{O}_X} \mathscr{L}^{-1}
\longrightarrow{}
F_m\mathscr{D}_X\otimes_{\mathscr{O}_X} \mathscr{L}^{-1}
\longrightarrow{}
\Sym^m\mathscr{T}_X\otimes_{\mathscr{O}_X} \mathscr{L}^{-1}
\longrightarrow0.$$
By the minimality of $m$, we have $(\sigma_m\otimes \Id_{\mathscr{L}^{-1}})(s)\neq 0$.

Since $\pi_*\mathscr{O}_{\mathbb{P}_X(T_X)}(m)
\simeq\Sym^m \mathscr{T}_X$ (\cite[\nopp 01XX]{stacks-project}), by the projection formula (\cite[\nopp 01E8]{stacks-project}), we obtain $\pi_*\bigl(\mathcal O_{\mathbb{P}_X(T_X)}(m)\otimes_{\mathscr{O}_{\mathbb{P}_X(T_X)}}\pi^*\mathscr{L}^{-1}\bigr)
\simeq\pi_*\mathcal O_{\mathbb{P}_X(T_X)}(m)\otimes_{\mathscr{O}_X} \mathscr{L}^{-1}
\simeq\operatorname{Sym}^m\mathscr{T}_X\otimes_{\mathscr{O}_X} \mathscr{L}^{-1}$, in particular, $$\Gamma(X,\Sym^m\mathscr{T}_X\otimes_{\mathscr{O}_X} \mathscr{L}^{-1})\simeq \Gamma\bigl(\mathbb{P}_X(T_X),
\mathcal O_{\mathbb{P}_X(T_X)}(m)\otimes_{\mathscr{O}_{\mathbb{P}_X(T_X)}}\pi^*\mathscr{L}^{-1}\bigr).$$
Under the above isomorphism, the nonzero global section $(\sigma_m\otimes \Id_{\mathscr{L}^{-1}})(s)$ gives a nonzero global section of the line bundle $\mathcal O_{\mathbb{P}_X(T_X)}(m)\otimes_{\mathscr{O}_{\mathbb{P}_X(T_X)}}\pi^*\mathscr{L}^{-1}$, which is a regular section because the scheme $\mathbb{P}_X(T_X)$ is integral. Hence, there is an effective Cartier divisor $E\subset \mathbb{P}_X(T_X)$ such that $\mathscr{O}_{\mathbb{P}_X(T_X)}(E)\simeq\mathscr{O}_{\mathbb{P}_X(T_X)}(m)\otimes_{\mathscr{O}_{\mathbb{P}_X(T_X)}}\pi^*\mathscr{L}^{-1}$ (\cite[\nopp 01X0]{stacks-project}). Therefore, we have
\begin{align*}
    \mathscr{O}_{\mathbb{P}_X(T_X)}(m+1)&\simeq \big(\mathscr{O}_{\mathbb{P}_X(T_X)}(1)\otimes_{\mathscr{O}_{\mathbb{P}_X(T_X)}}\pi^*\mathscr{L}\big)\otimes_{\mathscr{O}_{\mathbb{P}_X(T_X)}}\big(\mathscr{O}_{\mathbb{P}_X(T_X)}(m)\otimes_{\mathscr{O}_{\mathbb{P}_X(T_X)}}\pi^*\mathscr{L}^{-1}\big)\\
    &\simeq \big(\mathscr{O}_{\mathbb{P}_X(T_X)}(1)\otimes_{\mathscr{O}_{\mathbb{P}_X(T_X)}}\pi^*\mathscr{L}\big)\otimes_{\mathscr{O}_{\mathbb{P}_X(T_X)}}\mathscr{O}_{\mathbb{P}_X(T_X)}(E).
\end{align*}
Recall that, by our choice of $\mathscr{L}$, $\mathscr{O}_{\mathbb{P}_X(T_X)}(1)\otimes_{\mathscr{O}_{\mathbb{P}_X(T_X)}}\pi^*\mathscr{L}$ is ample. By Kodaira's lemma (\cite[Corollary~2.2.7]{PositivityinalgebraicgeometryI}),  we conclude that $\mathscr{O}_{\mathbb{P}_X(T_X)}(1)$ is big.
\end{proof}

\section{Global differential operators}

Let $X$ be a smooth projective D-affine variety over $\mathbb{C}$.
In this section, we establish a key consequence of the D-affinity of $X$, which will serve as the starting point for the proof of the nefness of $T_X$.
The main result (\Cref{propofsurjectivity}) in this section says that the sheaf of differential operators $\mathscr{D}_X$ is generated by its global sections as a right $\mathscr{O}_X$-module.

Consider the following homomorphism of right $\mathscr{O}_X$-modules:
\begin{equation}\label{equationofmu}
    \mu\colon \Gamma(X, \mathscr{D}_X)\otimes_{\mathbb{C}}\mathscr{O}_X\longrightarrow \mathscr{D}_X, \;\;\;  P\otimes f\longmapsto Pf,
\end{equation}
where $Pf$ is defined by the structure of the right $\mathscr{O}_X$-module of $\mathscr{D}_X$, see \Cref{Notations}.
\begin{proposition}\label{propofsurjectivity}
    The homomorphism $\mu$ is surjective. 
\end{proposition}
\noindent
Let $\pr_1, \pr_2\colon X\times_{\mathbb{C}}X\longrightarrow X$ be the projections onto the first and second factors. For any affine subvariety $V\subset X$, let $q_V\colon X\times_{\mathbb{C}}V\rightarrow X$ be the projection onto $X$. Let $\mathscr{D}_1\coloneq \mathscr{D}_{X\times_{\mathbb{C}}X/X}$ be the sheaf of relative differential operators with respect to $\pr_2$.
Let $i_{\Delta}\colon X\longhookrightarrow X\times_{\mathbb{C}}X$ be the diagonal closed immersion, and let $\mathscr{I}_{\Delta} \subset \mathscr{O}_{X\times_{\mathbb{C}}X}$ be the subsheaf of ideals. We first establish two isomorphisms of right $\mathscr{O}_X$-modules.

\begin{lemma}\label{lemma1}
    $\pr_{2\ast}(\mathscr{D}_1)\cong \Gamma(X, \mathscr{D}_X)\otimes_{\mathbb{C}}\mathscr{O}_X$.
\end{lemma}

\begin{proof}
    Let $V\subset X$ be an affine open subvariety. By \cite[proposition~16.4.5, proposition~16.8.4]{EGAIV4}, we have a canonical isomorphism of $\mathscr{O}_{X\times_{\mathbb{C}}V}$-sheaves $q_V^{\ast}\mathscr{D}_X\cong\mathscr{D}_{X\times_{\mathbb{C}}V/V}=\mathscr{D}_1\vert_{X\times_{\mathbb{C}}V}$. By applying flat base change theorem (\cite[02KH]{stacks-project}) to the following Cartesian diagram
   $$\begin{tikzcd}
X \times_{\mathbb{C}} V
    \arrow[r, "q_V"]
    \arrow[d, "\pr_V"']
    & X \arrow[d] \\
V \arrow[r]
    & \Spec\mathbb{C},
\end{tikzcd}$$
we get an isomorphism $\Gamma(X, \mathscr{D}_X)\otimes_{\mathbb{C}}\mathbb{C}[V]\cong\Gamma(X\times_{\mathbb{C}}V, \mathscr{D}_1)$. Then, \Cref{lemma1} follows by varying $V$.
\end{proof}

\begin{lemma}\label{lemma2}
    $\pr_{2\ast}(\mathscr{D}_1/(\mathscr{D}_1 \mathscr{I}_{\Delta}))\cong \mathscr{D}_X$.
\end{lemma}

\begin{proof}
    In this proof, we regard $\mathscr{D}_1$ and $\mathscr{D}_X$ as \emph{quasi-coherent} modules with respect to their \emph{right} module structures over $\mathscr{O}_{X\times_{\mathbb{C}}X}$ and $\mathscr{O}_X$ (\cite[\S~16.8.5, proposition~16.8.6]{EGAIV4}).
    By the projection formula for closed immersions (\cite[0B55]{stacks-project}), we have 
    \begin{align}
        i_{\Delta\ast}i_{\Delta}^{\ast}(\mathscr{D}_1)\cong \mathscr{D}_1\otimes_{\mathscr{O}_{X\times_{\mathbb{C}}X}}i_{\Delta\ast}(\mathscr{O}_{X})\cong \mathscr{D}_1\otimes_{\mathscr{O}_{X\times_{\mathbb{C}}X}}(\mathscr{O}_{X\times_{\mathbb{C}}X}/\mathscr{I}_{\Delta})\cong \mathscr{D}_1/ \mathscr{D}_1 \mathscr{I}_{\Delta}.
    \end{align}
    Since $\pr_1 \circ i_{\Delta}=\pr_2\circ i_{\Delta}=\Id_X$, we have 
    $$\pr_{2\ast}(\mathscr{D}_1/(\mathscr{D}_1 \mathscr{I}_{\Delta}))\cong \pr_{2\ast}(i_{\Delta\ast}i_{\Delta}^{\ast}(\mathscr{D}_1))\cong \pr_{2\ast}(i_{\Delta\ast}i_{\Delta}^{\ast}(\pr_1^{\ast}(\mathscr{D}_X))\cong \mathscr{D}_X,$$
    where the second isomorphism follows from \cite[proposition~16.4.5, proposition~16.8.4]{EGAIV4}.
\end{proof}

\begin{proof}[Proof of \Cref{propofsurjectivity}]
   Consider the following short exact sequence of quasi-coherent \emph{left} $\mathscr{O}_{X\times_{\mathbb{C}}X}$-modules
    \begin{equation}\label{1}
        0\rightarrow \mathscr{D}_1 \mathscr{I}_{\Delta}\rightarrow \mathscr{D}_1\rightarrow      \mathscr{D}_1/ \mathscr{D}_1 \mathscr{I}_{\Delta}      \rightarrow0.
    \end{equation}
For any affine subvariety $V\subset X$, since $q_V$ is an affine morphism, by, for instance, \cite[0G9R]{stacks-project}, the direct image functor $q_{V\ast}$ is exact. In particular, we get the surjective homomorphism of sheaves from \Cref{1}
    \begin{equation*}
        q_{V\ast}(\mathscr{D}_1)\twoheadrightarrow      q_{V\ast}(\mathscr{D}_1/ \mathscr{D}_1 \mathscr{I}_{\Delta}). 
    \end{equation*}
Since $X$ is D-affine, by applying the functor $\Gamma(X, -)$, it follows that the natural map $\Gamma(X\times_{\mathbb{C}}V,\mathscr{D}_1)\rightarrow \Gamma(X\times_{\mathbb{C}}V,\mathscr{D}_1/ \mathscr{D}_1 \mathscr{I}_{\Delta})$ is surjective. Since $V$ is an \emph{arbitrary} affine open subvariety, we get the surjectivity of the homomorphism of sheaves
\begin{equation}\label{2}
    \pr_{2\ast}(\mathscr{D}_1)  \rightarrow \pr_{2\ast}(\mathscr{D}_1/(\mathscr{D}_1 \mathscr{I}_{\Delta})).
\end{equation}
The surjectivity of $\mu$ then follows by \Cref{lemma1} and \Cref{lemma2}.
\end{proof}

\section{Spreading out}
\noindent

The main goal of this section is to spread out the $\mathbb{C}$-variety $X$ to a smooth projective family such that the surjectivity of the homomorphism $\mu$ (\Cref{equationofmu}) holds in each fiber after replacing $\mathscr{D}_X$ with sheaf of crystalline differential operators in positive characteristic. Let $X$ be a smooth projective D-affine variety over $\mathbb{C}$ in this section, and let $n\coloneq \dim(X)$.

\begin{proposition}\label{propositionofspreadout}
    There exist a finitely generated $\mathbb{Z}$-subalgebra $R\subset \mathbb{C}$, a smooth projective scheme $\mathcal{X}$ over $S\coloneq \Spec(R)$
    satisfying
    \begin{itemize}
        \item[(i)] $\mathcal{X}_{\mathbb{C}}\cong X$;
        \item[(ii)] there are a finite affine open cover $\mathcal{X}=\bigcup_{1\leq i\leq l}\mathcal{U}_i$, global differential operators $Q_{1},...,Q_{r}\in \Gamma(\mathcal{X},U_{\mathscr{O}_{\mathcal{X}}}(\mathscr{T}_{\mathcal{X}/S}))$ and étale morphisms $\mathcal{U}_i\rightarrow \mathbb{A}_S^n$ which determine frames $\{\mathbb{\partial}_{ik}\in \Gamma(\mathcal{U}_i,\mathscr{T}_{\mathcal{X}/S})\vert 1\leq k\leq n\}$ of $\mathscr{T}_{\mathcal{X}/S}\vert_{\mathcal{U}_i}$ such that $\partial_{ik}=\sum_{j=1}^{r} Q_j\vert_{\mathcal{U}_i} f_{ijk}$ holds for some $f_{ijk}\in \Gamma(\mathcal{U}_i, \mathscr{O}_{\mathcal{X}})$.
    \end{itemize}
\end{proposition}

\begin{proof}
   Since $X$ is quasi-compact and is smooth over $\mathbb{C}$, by \Cref{propofsurjectivity}, there exist
\begin{itemize}
        \item a finite affine open cover
    \begin{equation*}
        X=\bigcup_{i=1}^l U_i
    \end{equation*}
    and étale coordinates, i.e., étale morphisms 
    \begin{equation*}
        \varphi_i=(x_{ij})_{1\leq j\leq n}\colon U_i\longrightarrow \mathbb{A}^n_{\mathbb{C}}, \text{where } x_{ij}\in \Gamma(U_i, \mathscr{O}_X),
    \end{equation*}
    which give the frame $\{\partial_{ik}\in \Gamma(U_i,\mathscr{T}_X)\vert 1\leq k\leq n\}$ of $\mathscr{T}_X\vert_{U_i}$ determined by $\partial_{ik}(x_{ij})=\delta_{kj}$;
    \item global differential operators $P_1,...,P_r\in \Gamma(X, \mathscr{D}_X)$ and regular functions $f_{ijk}\in \Gamma(U_i, \mathscr{O}_X)$
\end{itemize}
     such that 
    \begin{equation}\label{local1}
        \partial_{ik}=\sum_{j=1}^{r} P_j\vert_{U_i} f_{ijk}, \text{ for } 1\leq i\leq l,\;1\leq k\leq n.
    \end{equation}
    
    We write $\mathbb{C}$ as the direct limit of its finitely generated $\mathbb{Z}$-subalgebras: $\mathbb{C}=\varinjlim_{\lambda\in \Lambda} R_{\lambda}$, where the partial order is $\lambda\leq \mu \iff R_{\lambda}\subseteq R_{\mu}$. Let $S_{\lambda}\coloneq \Spec(R_{\lambda})$ and $S_{\infty}\coloneq \Spec(\mathbb{C})$. 

    By \cite[théorème 8.8.2, scholie 8.8.3]{EGAIV3}, there is an index $\lambda_0\in \Lambda$ such that we can spread out the $S_{\infty}$-schemes $X$ and $U_i$, the $S_{\infty}$-open immersions $j_i\colon U_i\hookrightarrow X$ and the  $S_{\infty}$-morphisms $\varphi_i$ to $S_{\lambda_0}$-schemes (of finite presentation) $\mathcal{X}_{\lambda_0}$ and $\mathcal{U}_{i,\lambda_0}$, $S_{\lambda_0}$-morphisms $j_{i,\lambda_0}\colon \mathcal{U}_{i,\lambda_0}\rightarrow \mathcal{X}_{\lambda_0}$ and $\varphi_{i,\lambda_0}\colon \mathcal{U}_{i,\lambda_0}\rightarrow \mathbb{A}^n_{S_{\lambda_0}}$. 
    For $\lambda\geq \lambda_0$, let 
    $$\mathcal{X}_{\lambda}\coloneq \mathcal{X}_{\lambda_0}\times_{S_{\lambda_0}}S_{\lambda},\;\;\mathcal{U}_{i,\lambda}\coloneq \mathcal{U}_{i,\lambda_0}\times_{S_{\lambda_0}}S_{\lambda},\;\;j_{i,\lambda}\coloneq j_{i,\lambda_0}\times_{S_{\lambda_0}}\Id_{S_{\lambda}},\;\;\varphi_{i,\lambda}\coloneq\varphi_{i,\lambda_0}\times_{S_{\lambda_0}}\Id_{S_{\lambda}}.$$
    By taking $\lambda_0$ big enough, we can further assume that $\mathcal{X}_{\lambda_0}$ is smooth projective over $S_{\lambda_0}$ (\cite[proposition 17.7.8(ii)]{EGAIV4}, \cite[théorème~8.10.5(xiii)]{EGAIV3}), each $\mathcal{U}_{i,\lambda_0}$ is affine (\cite[théorème~8.10.5(viii)]{EGAIV3}), $j_{i,\lambda_0}$ are open immersions (\cite[théorème~8.10.5(iii)]{EGAIV3}), $\mathcal{X}_{\lambda_0}$ is covered by the union of $\{\mathcal{U}_{i,\lambda_0}\}_{1\leq i\leq l}$ (\cite[théorème~8.10.5(vi)]{EGAIV3}) and $\varphi_{i,\lambda_0}$ are étale morphisms (\cite[proposition 17.7.8(ii)]{EGAIV4}). The étale morphism $\varphi_{i,\lambda_0}\colon \mathcal{U}_{i,\lambda_0}\rightarrow \mathbb{A}^n_{S_{\lambda_0}}$ is determined by n regular functions $x_{ij,\lambda_0}\in \Gamma(\mathcal{U}_{i,\lambda_0}, \mathscr{O}_{\mathcal{X}_{\lambda_0}})$, which gives the frame $\{\partial_{ik,\lambda_0}\in \Gamma(\mathcal{U}_{i,\lambda_0},\mathscr{T}_{\mathcal{X}_{\lambda_0}/S_{\lambda_0}})\vert 1\leq k\leq n\}$ of $\mathscr{T}_{\mathcal{X}_{\lambda_0}/S_{\lambda_0}}\vert_{\mathcal{U}_{i,\lambda_0}}$ determined by $\partial_{ik,\lambda_0}(x_{ij,\lambda_0})=\delta_{kj}$.

    For any $\mu\geq \lambda\geq \lambda_0$, let $\pr_{\mu\lambda}\colon \mathcal{X}_{\mu}\rightarrow \mathcal{X}_{\lambda}$ be the canonical morphism induced by the transition map $S_{\mu}\rightarrow S_{\lambda}$.    
    Since $\mathcal{X}_{\lambda_0}$ is smooth over $S_{\lambda_0}$, the formation of the sheaf of relative differentials $\Omega^1_{ \mathcal{X}_{\lambda_0}/S_{\lambda_0}}$ commutes with arbitrary base change \cite[\nopp 01V0]{stacks-project}. By taking duals, we obtain a canonical isomorphism  $\pr_{\mu\lambda}^{\ast}(\mathscr{T}_{\mathcal{X}_{\lambda}/S_{\lambda}})\xlongrightarrow{\cong}\mathscr{T}_{\mathcal{X}_{\mu}/S_{\mu}}$, which, by the compatibility of crystalline differential operators with arbitrary base change (\cite[\S~2.1]{Onthep-supportsofaholonomicD-module}), induces a canonical isomorphism
    $$\pr_{\mu\lambda}^{\ast}(U_{\mathscr{O}_{\mathcal{X}_{\lambda}}}(\mathscr{T}_{\mathcal{X}_{\lambda}/S_{\lambda}}))\xlongrightarrow{\sim}U_{\mathscr{O}_{\mathcal{X}_{\mu}}}(\mathscr{T}_{\mathcal{X}_{\mu}/S_{\mu}}).$$
    Moreover, since $\mathrm{char}(\mathbb{C})=0$, we have $U_{\mathscr{O}_X}(\mathscr{T}_{X/\mathbb C})\simeq\mathscr{D}_X$ (c.f., \cite[\S~2.1]{Onthep-supportsofaholonomicD-module}).
    Then, by applying \cite[corollaire~8.5.4]{EGAIV3} to the quasi-coherent sheaves $\mathscr{O}_{\mathcal{U}_{i,\lambda}}$, $U_{\mathscr{O}_{\mathcal{U}_{i,\lambda}}}(\mathscr{T}_{\mathcal{U}_{i,\lambda}/S_{\lambda}})$ and $U_{\mathscr{O}_{\mathcal{X}_{\lambda}}}(\mathscr{T}_{\mathcal{X}_{\lambda}/S_{\lambda}})$ respectively, we get canonical bijections
    \begin{align}\label{limit}    
\varinjlim_{\lambda\geq\lambda_0}
\Gamma(\mathcal{U}_{i,\lambda},\mathscr{O}_{\mathcal{U}_{i,\lambda}})
\xlongrightarrow{\sim}
\Gamma(U_i,\mathscr{O}_{U_i}),\\
\varinjlim_{\lambda\geq\lambda_0}
\Gamma(\mathcal{U}_{i,\lambda},U_{\mathscr{O}_{\mathcal{U}_{i,\lambda}}}(\mathscr{T}_{\mathcal{U}_{i,\lambda}/S_{\lambda}}))
\xlongrightarrow{\sim}
\Gamma(U_i,\mathscr{D}_{U_i})\label{eq:target},
\\
\varinjlim_{\lambda\geq\lambda_0}
\Gamma(\mathcal{X}_\lambda,U_{\mathscr{O}_{\mathcal{X}_{\lambda}}}(\mathscr{T}_{\mathcal{X}_{\lambda}/S_{\lambda}}))
\xlongrightarrow{\sim}
\Gamma(X,\mathscr{D}_X).
    \end{align}
Thus, there exists an index $\lambda_1\geq \lambda_0$ such that we can spread out $P_1,...,P_r\in \Gamma(X, \mathscr{D}_X)$ and $f_{ijk}\in \Gamma(U_i, \mathscr{O}_X)$ to $P_{1,\lambda_1},...,P_{r,\lambda_1}\in \Gamma(\mathcal{X}_{\lambda_1},U_{\mathscr{O}_{\mathcal{X}_{\lambda_1}}}(\mathscr{T}_{\mathcal{X}_{\lambda_1}/S_{\lambda_1}}))$ and $f_{ijk,\lambda_1}\in \Gamma(\mathcal{U}_{i,\lambda_1},\mathscr{O}_{\mathcal{U}_{i,\lambda_1}})$.
Finally, according to \Cref{local1} and \Cref{eq:target}, the desired equations in (ii) follow by further enlarging $\lambda_1$.
\end{proof}

Next, we extend the generation relation of \emph{first-order} differential operators with coefficients on the right over $\mathcal{X}$, established in \Cref{propositionofspreadout}, to crystalline differential operators of \emph{arbitrary} order over a geometric fiber of $\mathcal{X}$.

\begin{corollary}\label{globalcorollary}
    Retain the notations of \Cref{propositionofspreadout}. For any closed point $s\in S$, let $Y$ be the geometric fiber $\mathcal{X}\times_S \overline{\kappa(s)}$. There are global differential operators $q_1,...,q_r\in \Gamma(Y, U_{\mathscr{O}_Y}(\mathscr{T}_Y))$ and a finite affine open cover $Y=\bigcup U_i$ such that, for any $U_i$, we have 
    \begin{equation}\label{equationcor}
        \Gamma(U_i, U_{\mathscr{O}_Y}(\mathscr{T}_Y))=\sum_{w}w\Gamma(U_i,\mathscr{O}_Y),
    \end{equation}
    where $w$ ranges over finite multiplications of $q_1\vert_{U_i},...,q_r\vert_{U_i}$ (empty multiplication is the unit $1$).
\end{corollary}

\begin{proof}
  For notational simplicity, let $M$ be the object on the right-hand side of \Cref{equationcor}. Let $q_1,...,q_r\in \Gamma(Y, U_{\mathscr{O}_Y}(\mathscr{T}_Y))$, $U_i\subset Y$ and $\underline{\partial_{ik}}\in \Gamma(U_i, \mathscr{T}_{U_i})$ be the specializations of $Q_1,...,Q_r$, $\mathcal{U}_i$ and $\partial_{ik}$ in \Cref{propositionofspreadout} respectively.

  It is clear that $M\subset \Gamma(U_i, U_{\mathscr{O}_Y}(\mathscr{T}_Y))$. We now focus on the inverse direction. For any $f\in \Gamma(U_i, \mathscr{O}_Y)$, by the defining relations of the universal enveloping algebra of Lie algebroid, we have 
  $$f\underline{\partial_{ik}}=\underline{\partial_{ik}}f-\underline{\partial_{ik}}(f).$$
  Hence, for any finite multiplication $w$ of $q_1\vert_{U_i},...,q_r\vert_{U_i}$, we have 
  $$(wf)\underline{\partial_{ik}}=w \underline{\partial_{ik}}f-w\underline{\partial_{ik}}(f)=\sum_{j=1}^{r} w q_j\vert_{U_i} \underline{f_{ijk}}f-w \underline{\partial_{ik}}(f)\in M,$$
  where the condition (ii) of \Cref{propositionofspreadout} is used in the second equality. Finally, by the PBW theorem for crystalline differential operators \cite[\S~1.2]{Localizationofmodulesforsemisimpleliealgera}, the $\Gamma(U_i, U_{\mathscr{O}_Y}(\mathscr{T}_Y))$, as a $\overline{\kappa(s)}$-algebra, is generated by $\Gamma(U_i, \mathscr{O}_Y)$ and $\{\underline{\partial_{ik}}\}_{1\leq k\leq n}$. Since $M$ contains the unit $1\in \Gamma(U_i, \mathscr{O}_Y)$ and is stable under right multiplication by these generators, we conclude that $M=\Gamma(U_i, U_{\mathscr{O}_Y}(\mathscr{T}_Y))$.
\end{proof}

\begin{remark}
     In particular, by the PBW theorem and \Cref{globalcorollary}, the homomorphism of sheaves $$\mu\colon \Gamma(Y, U_{\mathscr{O}_Y}(\mathscr{T}_Y))\otimes_{\overline{\kappa(s)}}\mathscr{O}_Y\longrightarrow U_{\mathscr{O}_Y}(\mathscr{T}_Y)$$ induced by right $\mathscr{O}_Y$-module structure of $U_{\mathscr{O}_Y}(\mathscr{T}_Y)$ is surjective.
\end{remark}

\section{Passing to positive characteristic}
Retain the notations of \Cref{propositionofspreadout}.
Consider a closed point $s\in S$. Let $k\coloneq \overline{\kappa(s)}$, and let $Y/k$ be the corresponding geometric fiber, which is smooth and projective. By \cite[00GB, 00GC]{stacks-project}, the residue field $\kappa(s)$ is a finite field. Let $\mathrm{char}(k)=p\textgreater 0$. By \Cref{globalcorollary}, we have global differential operators $q_1,...,q_r\in \Gamma(Y, U_{\mathscr{O}_Y}(\mathscr{T}_Y))$ and a finite affine open cover 
\begin{equation}\label{equationcover}
    Y=\bigcup U_i
\end{equation}
so that \Cref{equationcor} holds for each $U_i$.

The goal of this section is to prove that the tangent bundle $T_Y$ of $Y$ is nef (\Cref{propnefness}). The idea is to exploit the Azumaya structure of the sheaf of crystalline differential operators to translate the operator identities (\Cref{equationcor}) into a geometric statement about the Frobenius-twisted cotangent bundle (\Cref{corollarydetect}).

\subsection{Matrices with constant eigenvalues}\label{subsectionconstanteigenvalues}
The goal of \Cref{subsectionconstanteigenvalues} is to show \Cref{corollarydetect} whose proof relies on \Cref{theoremfiniteness} and \Cref{lemmaeigenvalues}. Before coming to the proofs, we need to recall an Azumaya structure introduced in \cite{Localizationofmodulesforsemisimpleliealgera}, which enables us to use representation theory.

For a local vector field $\partial\in \mathscr{T}_Y$, let $\partial^{[p]}\in \mathscr{T}_Y$ be the derivation obtained by composing $\partial$ with itself $p$ times. We define a homomorphism of $\mathscr{O}_{Y^{(1)}}$-sheaves:
$$\iota\colon \mathscr{T}_{Y^{(1)}}\longrightarrow F_{Y/k\ast}(U_{\mathscr{O}_Y}(\mathscr{T}_{Y})),\;\; \partial\longmapsto \partial^p-\partial^{[p]}.$$
By \cite[Lemma~1.3.1(a), Lemma~1.3.2]{Localizationofmodulesforsemisimpleliealgera}, $\iota$ extends uniquely to an isomorphism 
\begin{equation}\label{centerisomorphism}
\mathscr{O}_{T^{\ast}_{Y^{(1)}}/Y^{(1)}}\xlongrightarrow{\simeq}Z(F_{Y/k\ast}(U_{\mathscr{O}_Y}(\mathscr{T}_{Y})))
\end{equation}
sending $f\in\mathscr{O}_{Y^{(1)}}$ to $f^p$, which endows $F_{Y/k\ast}(U_{\mathscr{O}_Y}(\mathscr{T}_{Y}))$ with an $\mathscr{O}_{T^{\ast}_{Y^{(1)}}/Y^{(1)}}$-algebra structure.
Since the canonical projection $\rho\colon T^{\ast}_{Y^{(1)}}\rightarrow Y^{(1)}$ is an affine morphism, this naturally gives a quasi-coherent module $\mathscr{A}$ over $T^{\ast}_{Y^{(1)}}$ such that $\rho_{\ast}(\mathscr{A})=F_{Y/k\ast}(U_{\mathscr{O}_Y}(\mathscr{T}_{Y}))$, c.f., \cite[01SB]{stacks-project}.

\begin{theorem}\label{azumayatheorem}
    (\cite[Theorem~2.2.3]{Localizationofmodulesforsemisimpleliealgera}) $\mathscr{A}$ is an Azumaya algebra over $T^{\ast}_{Y^{(1)}}$.
\end{theorem}

Consider a closed point $y\in Y^{(1)}$, a nonzero cotangent vector $\eta\in (T_{Y^{(1)}}^*)_y$ and the line through it:
\begin{equation*}
    \ell: \mathbb{A}_k^{1} \longrightarrow T_{Y^{(1)}}^*,\;\; t\longmapsto t\eta.
\end{equation*}
Let $K\coloneq \overline{k(t)}$, and let $\xi\colon \Spec(K)\rightarrow \mathbb{A}_k^1$ be the geometric generic point of $\mathbb{A}_k^{1}$. Since every étale cover of $\Spec(K)$ splits (\cite[02GL]{stacks-project}), by \Cref{azumayatheorem}, we can fix an isomorphism of $K$-algebras
\begin{equation}\label{equationspliting}
     \psi\colon (\ell\xi)^{\ast}\mathscr{A} \cong \mathrm{M}_d(K),
\end{equation}
where $d=p^n$.
Note that, by the Skolem--Noether theorem (\cite[074Q]{stacks-project}), the isomorphism $\psi$ is unique up to an inner conjugation. Therefore, for every $$P\in\Gamma(Y,U_{\mathscr{O}_Y}(\mathscr{T}_Y))=\Gamma(Y^{(1)},F_{Y/k\ast}(U_{\mathscr{O}_Y}(\mathscr{T}_{Y})))=\Gamma(T^{\ast}_{Y^{(1)}},\mathscr{A}),$$ 
it makes sense to speak of the (reduced) characteristic polynomial of $\psi(P)$ and eigenvalues of $\psi(P)$.


\begin{lemma}\label{theoremfiniteness}
    Let $B=k\langle x_1,\ldots,x_r\rangle\subset \mathrm{M}_d(K)$ be a finitely generated $k$-subalgebra. If eigenvalues of each $b\in B$ belong to $k$, then $\dim_k(B)\textless \infty$.
\end{lemma}

\begin{proof}
    Let $B_K\subset \mathrm{M}_d(K)$ be the $K$-subalgebra generated by $B$, and let $V\coloneq K^d$ canonically viewed as a $B_K$-module. Take a composition serie of $V$:
    $$0=V_0\subsetneq V_1\subsetneq...\subsetneq V_s=V,\;\;\text{where } Q_i\coloneq V_i/V_{i-1} \text{ is  a simple } B_K \text{-module for }1\leq i\leq s.$$
    Let $\rho_i\colon B_K\rightarrow \End_K(Q_i)$ be the corresponding representations of $B_K$.  
    
    We choose a basis of $V_1$, then extend it to a basis of $V_2$, and continue inductively until we obtain a basis of $V$. Under this basis, any $b\in B$ is represented by a block upper triangular matrix whose diagonal blocks are matrices of $\rho_i(b)$ under the induced bases of $Q_i$. It follows that every eigenvalue of $\rho_i(b)$ is an eigenvalue of $b$, hence belongs to $k$ by the assumption. In particular, we have 
    $$\Tr(\rho_i(b))\in k,\text{for any }b\in B.$$

    Since $K$ is algebraically closed, Burnside's Theorem (\cite[(7.3), page~109]{Afirstcourseinnoncommutativerings}) implies that $\rho_i(B_K)=\End_K(Q_i)$ for $1\leq i\leq s$. Hence, we can choose $
    e_{i,1},\ldots,e_{i,d_i^2}\in\rho_i(B)$
    forming a $K$-basis of $\End_K(Q_i)$, where $d_i\coloneq \dim_K(Q_i)$.
    Since $\Tr(\rho_i(B))\subset k$, we have the following well-defined $k$-linear map
    $$\rho_i(B) \longrightarrow k^{d_i^2}, \;a \longmapsto
\bigl(\Tr(ae_{i,\alpha})\bigr)_{1\leq\alpha\leq d_i^2}$$
The nondegeneracy of the trace pairing on $\End_K(Q_i)$ implies that this map is injective, hence $\dim_k\rho_i(B)\leq d_i^2.$
    Let $ J\coloneq \ker\left(B\xrightarrow{\;(\rho_1,\ldots,\rho_s)\;}\prod_{i=1}^s\End_K(Q_i)\right).$
    Then $\dim_k(B/J)\leq\sum_{i=1}^s\dim_k\rho_i(B)\leq\sum_{i=1}^s d_i^2\textless\infty$. 
    
    Thus, to finish the proof, we are left to show $\dim_k(J)\textless\infty$.
    Note that, for every $b\in J$, we have $bV_i\subset V_{i-1}$ for $1\leq i\leq s$. It follows that $J^sV=0$. Since $B\subset \mathrm{M}_d(K)$ acts faithfully on $V$, we obtain $J^s=0$. By the filtration $0\subset J^{s-1}\subset...J^2\subset J$, we are reduced to show $\dim_k(J^{j-1}/J^j)\textless\infty$ for $2\leq j\leq s$. By the following surjective morphism of $B/J$-modules 
    $$(J/J^2)^{\otimes_{B/J}j-1}
    \twoheadrightarrow J^{j-1}/J^{j},\;\; (y_1+J^2)\otimes\cdots\otimes(y_{j-1}+J^2)
    \longmapsto y_1\cdots y_{j-1}+J^{j},$$
    we are further reduced to show $\dim_k(J/J^2)\textless\infty$. 

   Choose monomials $u_1=1,u_2,\ldots,u_m$ in the generators $x_1,\ldots,x_r$ whose residue classes $\overline{u_1},\ldots,\overline{u_m}$ form a $k$-basis of $B/J$. For $1\leq a\leq m$ and $1\leq j\leq r$, write
$\overline{u_a} \overline{x_j} 
=\sum_{b=1}^m\lambda_{ajb}\overline{u_b}$ where $\lambda_{ajb}\in k$. Let 
$$r_{aj}\coloneq u_ax_j-\sum_{b=1}^m\lambda_{ajb}u_b
\in J \;\;\text{and}\;\; I\coloneq\sum_{a=1}^m\sum_{j=1}^r Br_{aj}B
\subseteq J.$$
Let $\lambda\in J$ and set $U\coloneq \Span_k\{u_1,\ldots,u_m\}$. We first show, by induction on the length of monomials, that every monomial in $x_1,\ldots,x_r$ belongs to $U+I$. This is clear for the empty monomial since $u_1=1$. Suppose that $w$ is a monomial of positive length and write $w=w'x_j$, where $w'$ is a monomial of smaller length. By the induction hypothesis, $w'\in U+I$. Since $Ux_j\subseteq U+I$ and $Ix_j\subseteq I$, we obtain
$w=w'x_j\in (U+I)x_j\subseteq U+I$.
This completes the induction. Since $B=k\langle x_1,\ldots,x_r\rangle$, write $\lambda=u+y$ for $u\in U$ and $y\in I$. As $I\subseteq J$, we have
$u=\lambda-y\in U\bigcap J=0.$
Hence $\lambda=y\in I$ and $J=I$. In other words, $J/J^2$ is a finitely generated $(B/J, B/J)$-bimodule. Since $\dim_k(B/J)\textless\infty$, we conclude that $\dim_k(J/J^2)\textless\infty$.
\end{proof}

\begin{lemma}\label{lemmaeigenvalues}
    Let $y\in Y^{(1)}$ be a closed point, and let $\eta\in (T_{Y^{(1)}}^*)_y\backslash 0$. Assume that, for every $m\in \mathbb{Z}_{\geq 1}$ and every $h_m\in\Gamma(Y^{(1)},\Sym^m(\mathscr{T}_{Y^{(1)}}))$, we have $h_m(\eta)=0$. Then, for every $P\in\Gamma(Y,U_{\mathscr{O}_Y}(\mathscr{T}_Y))$, the characteristic polynomial of $\psi(P)$ (where $\psi$ is defined via \Cref{equationspliting}) belongs to $k[\lambda]$. In particular, the eigenvalues of $\psi(P)$ belong to $k$.
\end{lemma}

\begin{proof}
    Let $P\in\Gamma(Y,U_{\mathscr{O}_Y}(\mathscr{T}_Y))=\Gamma(T^{\ast}_{Y^{(1)}}, \mathscr{A})$. By \Cref{azumayatheorem}, there exists an étale cover $\{u_i:U_i\to T^{\ast}_{Y^{(1)}}\}_{i\in I}$ together with isomorphisms 
    $$\psi_i\colon u_i^{\ast}(\mathscr{A})
\xrightarrow{\sim}\mathrm{M}_d(\mathscr{O}_{U_i}).$$
Write the characteristic polynomial of $P_i\coloneq \psi_i(u_i^*P)
\in \mathrm{M}_d(\Gamma(U_i,\mathscr{O}_{U_i}))$ as $\det(\lambda I_d-P_i)=\lambda^d+c_{1,i}\lambda^{d-1}
+\cdots+c_{d,i}$, where $c_{j,i}\in\Gamma(U_i,\mathscr{O}_{U_i})$ for $1\leq j\leq d$. Let $U_{ij}\coloneq U_i\times_{T^{\ast}_{Y^{(1)}}}U_j$. Since every automorphism of a matrix algebra is Zariski locally inner(\cite[0A2K]{stacks-project}), by passing to a refinement of the étale cover if necessary, there exist $g_{ij}\in \GL_d(\Gamma(U_{ij}, \mathscr{O}_{U_{ij}}))$ such that
$$P_j\vert_{U_{ij}}=g_{ij}P_i\vert_{U_{ij}} g_{ij}^{-1}.$$
Consequently, we have $\det(\lambda I_d-P_j\vert_{U_{ij}})
=\det(\lambda I_d-g_{ij}P_i\vert_{U_{ij}} g_{ij}^{-1})
=\det\bigl(g_{ij}(\lambda I_d-P_i\vert_{U_{ij}})g_{ij}^{-1}\bigr)
=\det(\lambda I_d-P_i\vert_{U_{ij}}).$
Thus, for each $m$, the coefficients $\{c_{m,i}\}_{i\in I}$ agree on the overlaps $U_{ij}$, and then descend to a unique global regular function
$c_m\in\Gamma(T^{\ast}_{Y^{(1)}},\mathscr{O}_{T^{\ast}_{Y^{(1)}}})$ (\cite[03DT]{stacks-project}).
    
   Meanwhile, by assumption, for any $m\in \mathbb{Z}_{\geq 1}$ and any $h_m\in\Gamma(Y^{(1)},\Sym^m(\mathscr{T}_{Y^{(1)}}))$, we have $h_m(t\eta)=t^m h_m(\eta)=0$. In other words, every global regular function on $T_{Y^{(1)}}^*$ restricts to a constant in $k$ on the line through $\eta$. Hence, the coefficients of the (reduced) characteristic polynomial of $\psi(P)$ belong to $k$.

    In particular, since $k$ is algebraically closed, all eigenvalues of $\psi(P)$ belong to $k$ as well.
\end{proof}

\begin{proposition}\label{corollarydetect}
    There is an integer $m\textgreater 0$ and a section $h\in \Gamma(Y^{(1)},\Sym^m(\mathscr{T}_{Y^{(1)}}))$ such that $h(\eta)\neq 0$.
\end{proposition}

\begin{proof}
    Assume that, for every $m\in \mathbb{Z}_{\geq 1}$ and every $h\in\Gamma(Y^{(1)},\Sym^m(\mathscr{T}_{Y^{(1)}}))$, we have $h(\eta)=0$. We aim to get a contradiction.

    Since $F_{Y/k}$ is a universal homeomorphism (\cite[0CCB]{stacks-project}), let $x\coloneq F_{Y/k}^{-1}(y)\in Y$. Choose an affine open subvariety $U$ containing $x$ from the cover (\Cref{equationcover}), and, by shrinking it if necessary, we can assume that $T_{Y^{(1)}}\vert_{U^{(1)}}$ is a trivial vector bundle.
    Consider the  morphism of $k$-algebras
    \begin{align*}
        \varphi\colon \Gamma(U, U_{\mathscr{O}_Y}(\mathscr{T}_Y))=\Gamma(U^{(1)}, F_{Y/k\ast}U_{\mathscr{O}_Y}(\mathscr{T}_Y))=\Gamma(T^{\ast}_{U^{(1)}}, \mathscr{A})&\longrightarrow  (\ell\xi)^{\ast}\mathscr{A} \longrightarrow \mathrm{M}_d(K),\\
        D&\longmapsto \psi(D\otimes 1)
    \end{align*}
    where $\psi$ is \Cref{equationspliting}. Note that, by definition, $\varphi(Q\vert_U)=\psi(Q)$ for any $Q\in\Gamma(Y,U_{\mathscr{O}_Y}(\mathscr{T}_Y))$.

    \emph{First}, by \Cref{lemmaeigenvalues}, the eigenvalues of matrices in $k\langle \psi(q_1),...,\psi(q_r)\rangle$ belong to $k$. Then, by \Cref{theoremfiniteness}, we have $\dim_k k\langle \varphi(q_1\vert_{U}),...,\varphi(q_r\vert_{U})\rangle \textless \infty$.

     \emph{Second}, for $f\in \Gamma(U^{(1)},\mathscr{O}_{U^{(1)}})$, we have $F_{Y/k}^{\#}(f)\in \Gamma(U, Z(U_{\mathscr{O}_Y}(\mathscr{T}_Y)))$ (\cite[Lemma~1.3.2]{Localizationofmodulesforsemisimpleliealgera}). Hence $\varphi(F_{Y/k}^{\#}(f))=f(y)I_d$ for any $t\eta\in T^{\ast}_{U^{(1)}}$. Let $\mathfrak{m}_y\coloneq\{h\in \Gamma(U^{(1)},\mathscr{O}_{U^{(1)}})\vert h(y)=0\}$. Then $\varphi\vert_{\Gamma(U,\mathscr{O}_{U})}$ factors through the quotient ring $\Gamma(U,\mathscr{O}_{U})/ F_{Y/k}^{\#}(\mathfrak{m}_y)\Gamma(U,\mathscr{O}_{U})$. Moreover, we have
     $$\Gamma(U,\mathscr{O}_{U})/ F_{Y/k}^{\#}(\mathfrak{m}_y)\Gamma(U,\mathscr{O}_{U})\cong \Gamma(U,\mathscr{O}_{U})\otimes_{\Gamma(U^{(1)},\mathscr{O}_{U^{(1)}})}(\Gamma(U^{(1)},\mathscr{O}_{U^{(1)}})/\mathfrak{m}_y)=\Gamma(U,\mathscr{O}_{U})\otimes_{\Gamma(U^{(1)},\mathscr{O}_{U^{(1)}})} k,$$
     where the second equality holds because $k$ is algebraically closed and $y$ is a closed point. Since $F_{Y/k}$ is a finite morphism (\cite[0CCF]{stacks-project}), we conclude that $\dim_k(\varphi(\Gamma(U,\mathscr{O}_{U})))\textless \infty$. 

     Now, by the choice of $U$, we have  
     $$\Gamma(U, U_{\mathscr{O}_Y}(\mathscr{T}_Y))=\sum_{w}w\Gamma(U,\mathscr{O}_Y)\subset k\langle q_1\vert_{U},...,q_r\vert_{U}\rangle \Gamma(U,\mathscr{O}_Y),$$
     where $w$ ranges over finite multiplications of $q_1\vert_{U},...,q_r\vert_{U}$ (empty multiplication is the unit $1$). Combining with the above two finiteness results, we have 
     \begin{equation}\label{equationfiniteness}
         \dim_k(\varphi(\Gamma(U, U_{\mathscr{O}_Y}(\mathscr{T}_Y)))\textless \infty. 
     \end{equation}
     On the other hand, recall that, by our choice of $U$, $T_{Y^{(1)}}\vert_{U^{(1)}}$ is a trivial vector bundle. Hence there is a vector field $v\in \Gamma(U^{(1)}, \mathscr{T}_{U^{(1)}})$ such that $\eta(v_y)=1$. The function $z\colon T^{\ast}_{U^{(1)}}\rightarrow k,\;\alpha\mapsto \alpha(v)$ is a fiberwise linear regular function on $T^{\ast}_{U^{(1)}}$. The definition of $z$ and \Cref{centerisomorphism} imply that $\varphi(z)=t I_d$. Since $t$ is a transcendental element of $K$ over $k$, we have $ \dim_k(\varphi(\Gamma(U, U_{\mathscr{O}_Y}(\mathscr{T}_Y)))= \infty$, which contradicts \Cref{equationfiniteness}.
\end{proof}

\subsection{Nefness of the tangent bundle $T_Y$ in positive characteristic}
We now use \Cref{corollarydetect} to deduce the nefness of $T_Y$ by passing to the projective quotient $\mathbb{P}_{Y^{(1)}}(T_{Y^{(1)}})$. Let $\pi\colon \mathbb{P}_{Y^{(1)}}(T_{Y^{(1)}})\rightarrow Y^{(1)}$ be the natural bundle projection.

\begin{proposition}\label{propnefness}
   There is an integer $M\textgreater 0$ such that the line bundle $\mathscr{O}_{\mathbb{P}_Y(T_Y)}(M)$ is globally generated. In particular,
   the tangent bundle $T_Y$ is nef.
\end{proposition}

\begin{proof}
     By \cite[\nopp 01XX]{stacks-project}, for any $m\in \mathbb{Z}_{\geq0}$ we have $\pi_{\ast}(\mathscr{O}_{\mathbb{P}_{Y^{(1)}}(T_{Y^{(1)}})}(m))=\Sym^m\mathscr{T}_{Y^{(1)}}$. In particular, we have the bijection
    \begin{equation}\label{equationbijection}
        \Gamma(Y^{(1)},\Sym^m\mathscr{T}_{Y^{(1)}}) \cong \Gamma(\mathbb{P}_{Y^{(1)}}(T_{Y^{(1)}}), \mathscr{O}_{\mathbb{P}_{Y^{(1)}}(T_{Y^{(1)}})}(m)).
    \end{equation}
    For an $h\in \Gamma(Y^{(1)},\Sym^m\mathscr{T}_{Y^{(1)}})$, let $s_h\in \Gamma(\mathbb{P}_{Y^{(1)}}(T_{Y^{(1)}}), \mathscr{O}_{\mathbb{P}_{Y^{(1)}}(T_{Y^{(1)}})}(m))$ be its image under \Cref{equationbijection}. For a point $y\in Y^{(1)}$, a cotangent vector $\eta\in (\mathscr{T}^{\ast}_{Y^{(1)}})_y\backslash \{0\}$ and its projective class $[\eta]\in \mathbb{P}_{Y^{(1)}}(T_{Y^{(1)}})_y$, we \emph{claim} that 
    \begin{equation*}
        h(\eta)\neq 0 \iff s_h([\eta])\neq 0.
    \end{equation*}
    To see this, we explicitly write down the bijection (\Cref{equationbijection}) in a local chart. Choose an affine open subvariety $V\subset Y^{(1)}$ containing $y$ such that $\mathscr{T}_{Y^{(1)}}\vert_V\cong \bigoplus_{1\leq i\leq n}\mathscr{O}_Ve_i$ for some $e_i\in \Gamma(V, \mathscr{T}_{Y^{(1)}})$.
    For notational simplicity, we assume that $h$ is a monomial: $h=ge_1^{z_1}...e_n^{z_n}$ with $g\in k[V]$ and $\sum_{1\leq i\leq n}z_i=m$. Let $X_1,..., X_n$ be the homogeneous coordinates of $ \mathbb{P}_{V}(T_{V})$ corresponding to $e_1,...,e_n$, and let $\xi_i\coloneq \eta(e_{iy})$. Then, we have $[\eta]=[\xi_1\colon...\colon \xi_n]$ and assume that $\xi_j\neq 0$ for some $j\in \{1,...,n\}$. By trivializing $\mathscr{O}_{\mathbb{P}_{Y^{(1)}}(T_{Y^{(1)}})}(m)$ by the nowhere vanishing section $X_j^m$ over $D_{+}(X_j)$, our claim follows from 
    $$
\left(\frac{s_h\vert_{D_{+}(X_j)}}{X_j^m}\right)([\eta])
=\frac{g(y)\xi_1^{z_1}\ldots \xi_n^{z_n}}{\xi_j^m}
=\frac{h(\eta)}{\xi_j^m}.
$$

    Since $\mathbb{P}_{Y^{(1)}}(T_{Y^{(1)}})$ is quasi-compact, by the claim above and \Cref{corollarydetect}, we can find finitely many sections $s_i\in \mathscr{O}_{\mathbb{P}_{Y^{(1)}}(T_{Y^{(1)}})}(m_i)$ with $1\leq i\leq e$ and $m_i\in \mathbb{Z}_{\geq 1}$. Let $M\coloneq \lcm(m_1,...,m_e)$. Then, $\{s_i^{M/m_i}\}_{1\leq i\leq e}$ generates the line bundle $\mathscr{O}_{\mathbb{P}_{Y^{(1)}}(T_{Y^{(1)}})}(M)$. Pulling back the surjection $\mathscr{O}_{\mathbb{P}_{Y^{(1)}}(T_{Y^{(1)}})}^{\oplus e}\twoheadrightarrow \mathscr{O}_{\mathbb{P}_{Y^{(1)}}(T_{Y^{(1)}})}(M)$ along the canonical isomorphism of schemes $\mathbb{P}_Y(T_Y) \cong\mathbb{P}_{Y^{(1)}}(T_{Y^{(1)}})$ ($k$ is perfect), by the right exactness of the pullback functor, we conclude that $\mathscr{O}_{\mathbb{P}_Y(T_Y)}(M)$ is globally generated as well.

    In particular, for any closed curve $C\subset \mathbb{P}_Y(T_Y)$, we have $\Gamma(C,\mathscr{O}_{\mathbb{P}_Y(T_Y)}(M) )\neq 0$. Hence $\deg(\mathscr{O}_{\mathbb{P}_Y(T_Y)}(M)\vert_C)\geq 0$ (\cite[0B40~(1)]{stacks-project}). Since $M\textgreater 0$, it follows that $\deg(\mathscr{O}_{\mathbb{P}_Y(T_Y)}(1)\vert_C)\geq 0$.
\end{proof}

\section{From positive characteristic to $\mathbb{C}$}

In this section, we aim to show that $X$ is a Fano variety. For this, we first transfer the nefness result in \Cref{propnefness} back to characteristic zero in the following proposition.

\subsection{Nefness of the tangent bundle $T_X$ over $\mathbb{C}$}

\begin{proposition}\label{propositionnefness}
    The line bundle $\mathscr{O}_{\mathbb{P}_X(T_X)}(1)$ is nef.
\end{proposition}

\begin{proof}
    Assume that $\mathscr{O}_{\mathbb{P}_X(T_X)}(1)$ is not nef. Then, there exits an integral closed curve $C_0\subset \mathbb{P}_X(T_X)$ such that $\deg(\mathscr{O}_{\mathbb{P}_X(T_X)}(1)\vert_{C_0})\textless 0$. Denote by $i\colon C_0\hookrightarrow \mathbb{P}_X(T_X)$ the closed immersion. Let $\nu\colon C\rightarrow C_0$ be the normalization of $C_0$. Then, $C$ is a smooth projective curve over $\mathbb{C}$ (\cite[00PD, 0BXR]{stacks-project}).

    Write $\mathbb{C}$ as the direct limit of its finitely generated $\mathbb{Z}$-subalgebras: $\mathbb{C}=\varinjlim_{\lambda\in \Lambda} R_{\lambda}$, where the partial order is $\lambda\leq \mu \iff R_{\lambda}\subseteq R_{\mu}$. 
    By \cite[théorème~8.8.2, scholie~8.8.3]{EGAIV3} and \Cref{propositionofspreadout}, there is a finitely generated $\mathbb{Z}$-subalgebra $R\subset\mathbb{C}$ and we can spread out $X$, $C$ and $g\coloneq i\circ \nu$ to an $R$-scheme $\mathcal{X}$, and an $R$-scheme $\mathcal{C}$ and an $R$-morphism $g_R:\mathcal{C}\rightarrow \mathbb{P}_{\mathcal{X}}(T_{\mathcal{X}/S})$ such that the conditions of \Cref{propositionofspreadout} hold for $\mathcal{X}$, where $S\coloneq \Spec(R)$. By \cite[théorème~8.10.5(xiii)]{EGAIV3} and \cite[proposition~17.7.8(ii)]{EGAIV4}, we can further assume that $\mathcal{C}$ is smooth and projective over $S$; by \cite[proposition~9.5.5, proposition~9.7.8]{EGAIV3}, after shrinking $S$ if necessary, we can also assume that the fibers of $\mathcal{C}$ are geometrically connected and of pure dimension one.

    Let $\mathscr{N}\coloneq g_R^{\ast}\mathscr{O}_{\mathbb{P}_{\mathcal{X}}(T_{\mathcal{X}/S})}(1)$. By \cite[0B9T]{stacks-project}, the Euler characteristic functions $s\in S\mapsto\chi(\mathscr{N}_s)$ and $s\in S\mapsto\chi(\mathscr{O}_{\mathcal{C}_s})$ are both locally constant on $S$. Meanwhile, by the Riemann–Roch theorem (\cite[0BS6]{stacks-project}), we have $\deg(\mathscr{N}_s)=\chi(\mathscr{N}_s)-\chi(\mathscr{O}_{\mathcal{C}_s})$. Thus, the function $s\in S\mapsto \deg(\mathscr{N}_s)$ is also locally constant, hence \emph{constant} on $S$ because $R$ is an integral ring. 
    
    Furthermore, since the normalization morphism $\nu$ is a finite birational morphism (\cite[0BXR]{stacks-project}), pulling back along $\nu$ preserves the degree of line bundles (\cite[0AYU]{stacks-project}). 
    Let $K\coloneq \Frac(R)$.
    By the assumed inequality $\deg(\mathscr{O}_{\mathbb{P}_X(T_X)}(1)\vert_{C_0})\textless 0$, we have 
    $$\deg(\mathscr{N}_{\mathbb{C}})=\deg(\mathscr{N}_K)=\deg(g^{\ast}(\mathscr{O}_{\mathbb{P}_X(T_X)}(1)))=\deg(\nu^{\ast}i^{\ast}(\mathscr{O}_{\mathbb{P}_X(T_X)}(1)))=\deg(\mathscr{O}_{\mathbb{P}_X(T_X)}(1)\vert_{C_0})\textless 0,$$
    where the first equality holds because the degree of a line bundle is invariant under field extensions (\cite[0B59]{stacks-project}).
    By the constancy of the degree function discussed above, for a closed point $s\in S$, we have $\deg(\mathscr{N}_{\overline{s}})\textless 0 $. Since $\mathrm{char}(\kappa(s))=p\textgreater 0$ (\cite[00GB, 00GC]{stacks-project}), combining with the designed conditions on $\mathcal{X}$, we are allowed to apply \Cref{propnefness} to get the nefness of the tangent bundle $T_{\mathcal{X}_{\overline{s}}}$, which is a contradiction.
\end{proof}

\subsection{The Fano conclusion}

Before proceeding further, we first recall some notations and results from \cite{serrealbanese}. Let $V$ be an algebraic variety over $\mathbb{C}$. Let $l\neq 0$ be a prime number. Following \emph{loc. cit.,} we define
$$H^1(V; l)\coloneq \varprojlim_{V_i}\Aut_V(V_i),$$
where the index $V_i$ ranges over all Galois covers of $V$ whose Galois groups are commutative $l$-groups. The $H^1(V; l)$ is actually the maximal commutative pro-$l$ quotient of the étale fundamental group of $V$ (see \cite[03SF, 0BND]{stacks-project}). 

Now suppose that $G$ is a (connected) commutative algebraic group over $\mathbb{C}$. For any $n\in\mathbb{Z}_{\geq 1}$, consider the multiplication-by-$l^n$ morphism $[l^n]\colon G\rightarrow G, g\mapsto l^ng$, and let $G[l^n]$ be the kernel. Then, $[l^n]$ is a Galois étale cover of $G$ whose Galois group is $G[l^n]$ (\cite[Remark~4.3]{BrionSzamuely}). Hence, we have a canonical morphism:
$$\epsilon\coloneq H^1(G; l)\longrightarrow \mathrm{T}_{l}(G).$$
For any morphism $V\rightarrow G$, denote by $f_{\ast,l}\colon H^1(V; l)\rightarrow H^1(G; l)$ the morphism induced by the functoriality of étale fundamental groups. Consider the following composition of morphisms:
$$H^1(V; l)\xrightarrow{f_{\ast,l}} H^1(G; l)\xrightarrow{\epsilon}\mathrm{T}_{l}(G).$$
Also recall that $f$ is called maximal if the subset $\{f(x)-f(y)\vert x,y\in V\}$ generates $G$ and $f$ does not factor through any nontrivial isogeny $G'\rightarrow G$ (\cite[définition~2]{serrealbanese}).

\begin{theorem}\label{serresurjective}
    (\cite[théorème~10]{serrealbanese}) If $f$ is maximal, then $\epsilon\circ f_{\ast,l} $ is surjective.
\end{theorem}

\begin{theorem}\label{theoremfano}
    The variety $X$ is Fano, in particular is rationally connected.
\end{theorem}

\begin{proof}
    Since $X$ is $D$-affine, by \cite[Theorem~3.2]{OnsmoothprojectiveD-affinevarieties}, we have $\pi_1^{\text{ét}}(X)=0$, in particular, there is no nontrivial connected finite étale cover of $X$. Thus, $H^1(X; l)=0$. By applying \Cref{serresurjective} to the universal morphism $X\rightarrow \Alb(X)$ which is maximal (\cite[théorème~2]{serrealbanese}), we get a surjective map $H^1(X; l)\twoheadrightarrow \mathrm{T}_{l}(\Alb(X))=0$, hence
    $\mathrm{T}_{l}(\Alb(X))=0$. By \cite[Remark~8.4]{milneabelianvarieties}, $\mathrm{T}_{l}(\Alb(X))$ is a free $\mathbb{Z}_{l}$-module of rank $2\dim(\Alb(X))$. Therefore $\Alb(X)$ is trivial.

    By \cite[Main Theorem~3.5(ii),(iii)]{Demailly}, every compact K\"{a}hler manifold with nef tangent bundle admits a connected finite étale cover whose Albanese morphism is a smooth fibration with Fano fibers. By \Cref{propositionnefness}, this result applies to $X$ with the trivial finite étale cover and $X$ itself as the unique fiber of the Albanese morphism, and implies that $X$ is Fano. Finally, the rational connectedness of $X$ follows, see, for instance, \cite[\S~9.2.6]{poonenrationalpointsonvarieties}.
\end{proof}

\renewcommand{\bibname}{References}

\printbibliography

\end{document}